\documentclass[12pt]{amsart}
\usepackage{amsmath}
\usepackage{amsfonts}
\usepackage{amssymb}
\usepackage{amscd}
\usepackage{mathtools}
\usepackage{amsxtra}
\usepackage{amsthm}
\usepackage{graphicx}
\usepackage[abbrev,alphabetic]{amsrefs}
\RequirePackage[dvipsnames,usenames]{color}
\usepackage{soul,xcolor}
\setstcolor{red}
\usepackage{stmaryrd}
\usepackage{booktabs}
\usepackage{multirow}
\newtagform{tiny}{\tiny(}{)}
\usepackage{aliascnt}

\usepackage{mathtools}
\usepackage{hyperref}
\usepackage[margin=1.25in]{geometry}
\usepackage{mathrsfs}

\usepackage{amsthm}
\usepackage{comment}
\usepackage[all,cmtip]{xy}
\usepackage{tikz-cd}
\usetikzlibrary{cd}

\tikzcdset{
  cells={font=\everymath\expandafter{\the\everymath\displaystyle}},
}

\usepackage[all]{xy}

\usepackage{cleveref}

\makeatletter
\def\@tocline#1#2#3#4#5#6#7{\relax
  \ifnum #1>\c@tocdepth 
  \else
    \par \addpenalty\@secpenalty\addvspace{#2}%
    \begingroup \hyphenpenalty\@M
    \@ifempty{#4}{%
      \@tempdima\csname r@tocindent\number#1\endcsname\relax
    }{%
      \@tempdima#4\relax
    }%
    \parindent\z@ \leftskip#3\relax \advance\leftskip\@tempdima\relax
    \rightskip\@pnumwidth plus4em \parfillskip-\@pnumwidth
    #5\leavevmode\hskip-\@tempdima
      \ifcase #1
       \or\or \hskip 1em \or \hskip 2em \else \hskip 3em \fi%
      #6\nobreak\relax
    \hfill\hbox to\@pnumwidth{\@tocpagenum{#7}}\par
    \nobreak
    \endgroup
  \fi}
\makeatother

\newcommand{\rup}[1]{\lceil #1 \rceil}

\renewcommand{\P}{\mathbb{P}}

\newcommand{\Q}{\mathbb{Q}}

\newcommand{\F}{\mathbb{F}}

\newcommand{\A}{\mathbb{A}}

\newcommand{\cI}{\mathcal{I}}

\newcommand{\cO}{\mathcal{O}}

\newcommand{\m}{\mathfrak{m}}

\newcommand{\red}{\mathrm{red}}

\newcommand{\Proj}{\mathrm{Proj}}

\makeatletter
\DeclareRobustCommand{\graded}{%
    \@ifnextchar\bgroup{\graded@with}{\ensuremath{\gr}}%
}
\newcommand{\graded@with}[1]{\ensuremath{#1\mathrm{-gr}}}
\makeatother

\makeatletter
\DeclareRobustCommand{\comp}[1]{%
    \@ifnextchar\bgroup{\comp@with{#1}}{\comp@without{#1}}%
}
\newcommand{\comp@without}[1]{\ensuremath{#1\mathrm{-comp}}}
\makeatother

\DeclareMathOperator{\Supp}{Supp}
\DeclareMathOperator{\Spec}{Spec}

\DeclareMathOperator{\Hom}{Hom}

\DeclareMathOperator{\Ext}{Ext}

\DeclareMathOperator{\Exc}{Exc}

\DeclareMathOperator{\Sym}{Sym}

\DeclareMathOperator{\dR}{dR}

\theoremstyle{plain}
\newtheorem{theorem}{Theorem}[section]
\newtheorem{conjecture}[theorem]{Conjecture}
\Crefname{conjecture}{Conjecture}{Conjectures}

\crefname{theoremA}{Theorem}{Theorems}
\Crefname{theoremA}{Theorem}{Theorems}

\newaliascnt{lemma}{theorem}
\newtheorem{lemma}[lemma]{Lemma}
\aliascntresetthe{lemma}
\crefname{lemma}{Lemma}{Lemmas}
\Crefname{lemma}{Lemma}{Lemmas}

\newaliascnt{proposition}{theorem}

\aliascntresetthe{proposition}
\crefname{proposition}{Proposition}{Propositions}
\Crefname{proposition}{Proposition}{Propositions}

\newaliascnt{corollary}{theorem}

\aliascntresetthe{corollary}
\crefname{corollary}{Corollary}{Corollaries}
\Crefname{corollary}{Corollary}{Corollaries}

\newaliascnt{claim}{theorem}

\aliascntresetthe{claim}
\crefname{claim}{Claim}{Claims}
\Crefname{claim}{Claim}{Claims}

 \newtheorem*{claim*}{Claim}

\theoremstyle{definition}
\newaliascnt{definition}{theorem}
\newtheorem{definition}[definition]{Definition}
\aliascntresetthe{definition}
\crefname{definition}{Definition}{Definitions}
\Crefname{definition}{Definition}{Definitions}

\newaliascnt{notation}{theorem}
\newtheorem{notation}[notation]{Notation}
\aliascntresetthe{notation}
\crefname{notation}{Notation}{Notations}
\Crefname{notation}{Notation}{Notations}

\newaliascnt{example}{theorem}
\newtheorem{example}[example]{Example}
\aliascntresetthe{example}
\crefname{example}{Example}{Examples}
\Crefname{example}{Example}{Examples}

\theoremstyle{remark}
\newaliascnt{remark}{theorem}
\newtheorem{remark}[remark]{Remark}
\aliascntresetthe{remark}
\crefname{remark}{Remark}{Remarks}
\Crefname{remark}{Remark}{Remarks}

\newaliascnt{setting}{theorem}

\aliascntresetthe{setting}
\crefname{setting}{Setting}{Settings}
\Crefname{setting}{Setting}{Settings}

\newaliascnt{construction}{theorem}

\aliascntresetthe{construction}
\crefname{construction}{Construction}{Constructions}
\Crefname{construction}{Construction}{Constructions}

\newaliascnt{warning}{theorem}

\aliascntresetthe{warning}
\crefname{warning}{Warning}{Warnings}

\numberwithin{equation}{section}

\makeatletter



\usepackage{mymacros_common_Ryo, mymacros_english_paper_Ryo}

\title[On Lipman's vanishing conjecture]{On Lipman's vanishing conjecture}

\author{Ryo Ishizuka}
\address{Institute of Science Tokyo, Tokyo 152-8551, Japan}
\email{ishizuka.r.ac@m.titech.ac.jp}

\author{Shou Yoshikawa}
\address{Institute of Science Tokyo, Tokyo 152-8551, Japan}
\email{yoshikawa.s.9fe9@m.isct.ac.jp}



\begin{document}

\begin{abstract}
We study Lipman's vanishing conjecture that $R^if_*(\omega_Y\otimes I\mcalO_Y)=0$ for $i>0$, where $f:Y\to\Spec R$ is a composition of blow-ups along regular centers over a regular local ring $R$ and $I\subseteq R$ is an ideal whose extension $I\mcalO_Y$ is invertible.
We prove this vanishing for successive closed-point blow-ups, in a stronger Kawamata--Viehweg form.
When positive-dimensional regular centers are allowed, we construct counterexamples in every positive characteristic.
Using logarithmic Hodge--Tate splitting introduced in \cite{ishizuka2026HodgeTate}, we also establish logarithmic Akizuki--Nakano vanishing for successive closed-point blow-ups of $F$-split $F$-finite regular projective varieties.
\end{abstract}

\maketitle 

\setcounter{tocdepth}{1}
\tableofcontents

\section{Introduction}

In this paper, we study the following conjecture.

\begin{conjecture}[Lipman's vanishing conjecture {\cite{lipman1994Adjoints}*{Conjecture~(2.2)}}]\label{conj:lipman-vanishing}
Let \(R\) be a regular local ring and let \(f:Y\to X:=\Spec R\) be a composition of blow-ups along regular centers.
Let \(I\subseteq R\) be a nonzero ideal such that \(I\mcalO_Y\) is invertible, and put \(\omega_{Y/X}:=\mcalH^0(f^!\mcalO_X)\).
Then
\[
R^if_*\bigl(\omega_{Y/X}\otimes_{\mcalO_Y}I\mcalO_Y\bigr)=0
\qquad(i>0).
\]
\end{conjecture}


In \cite{lipman2008Vanishing}, Lipman claimed to prove this conjecture for closed-point blow-ups using his Theorem~2.1.
However, as noted by Ishii in \cite{ishii2026KawamataViehweg}*{Section~1}, that theorem is incorrect, so the claimed proof does not establish the conjecture. See \cite{lipman2026Retraction} for his retraction of the claim.
Ishii proves \Cref{conj:lipman-vanishing} when \(f\) is a composition of blow-ups along closed points and $\dim R\leq 3$, and establishes a relative Kawamata--Viehweg vanishing theorem when all blow-up centers are rational points over the residue field of $R$ and its residue characteristic \(p\) satisfies $p\geq\dim R-1$.
For other partial results on this conjecture, see \cites{lipman1994Adjoints,hyry1998Briancon,hubl2002Logresolutions,ajit2025GrauertRiemenschneider}.

We extend Ishii's results for sequences of blow-ups at closed points as follows (\Cref{general-Lipman}).
In particular, \Cref{conj:lipman-vanishing} holds in this case.
For general regular centers, however, the conjecture fails: in every positive characteristic, we construct a counterexample over a four-dimensional regular local ring (see \Cref{counter-example}).

\begin{theorem}[{\Cref{Lipman's-vanishing}}]\label{general-Lipman}
Let $R$ be a regular local ring and let $f:Y\to X:=\Spec R$ be a composition of blow-ups along closed points.
Let $A$ be an $f$-nef $\Q$-divisor on $Y$ such that $\Supp\{A\}\subseteq\Exc(f)$.
Then
\[
R^if_*\omega_{Y/X}(\lceil A\rceil)=0
\qquad(i>0).
\]
\end{theorem}


The proof of \Cref{general-Lipman} requires global vanishing on the components of the exceptional divisor.
Each component is obtained from a projective space by successive blow-ups along closed points.
Our vanishing argument uses logarithmic Hodge--Tate splitting.

\begin{definition}[cf.~\cite{ishizuka2026HodgeTate}]\label{def:log-HT-split-Intro}
Let $X$ be a quasi-compact and quasi-separated regular $\mathbf F_p$-scheme, and let $D\subseteq X$ be a simple normal crossing divisor.
We say that $(X,D)$ is \emph{log HT-split}, if the morphism
\[
F^{\dR}_{(X,D)} \colon \mcalO_X\longrightarrow F_*\Omega^\bullet_{X/\F_p}(\log D)
\]
defined by the Frobenius homomorphism in degree zero admits a retraction in $\mcalD_{\mathrm{qcoh}}(X)$.
\end{definition}

If $X$ is $F$-split, then $(X,D)$ is log HT-split for every simple normal crossing divisor $D$.
Indeed, an $\mcalO_X$-linear retraction $s:F_*\mcalO_X\to\mcalO_X$ induces a retraction
\[
F_*\Omega^\bullet_{X/\mathbf F_p}(\log D)
\longrightarrow F_*\mcalO_X
\xrightarrow{s}\mcalO_X,
\]
where the first arrow is the projection onto degree zero.
In particular, every simple normal crossing pair on a projective space is log HT-split.

The global vanishing theorem needed for \Cref{general-Lipman} is the following.

\begin{theorem}[{\Cref{theo:Akizuki-Nakano-vanishing-global} and \Cref{lem:kv-point-blowups-imperfect}}]\label{general-KV-global}
Let $X$ be a projective regular integral scheme of dimension $d$ over a field $k$ of characteristic $p>0$, and let $D\subseteq X$ be a simple normal crossing divisor.
Assume that $(X,D)$ is log HT-split.
Let $f:Y\to X$ be a composition of blow-ups along closed points, and let $D_Y$ be the reduced sum of the strict transform of $D$ and the exceptional divisor of $f$.
Then, for every ample $\Q$-divisor $A$ on $Y$ with $\Supp\{A\}\subseteq D_Y$, we have
\[
H^q\bigl(Y,\omega_{Y/k}(\lceil A\rceil)\bigr)=0
\qquad(q>0),
\]
where $\omega_{Y/k}:=\mcalH^{-d}(g^!k)$ for the structure morphism $g:Y\to\Spec k$.

Furthermore, if $X$ is $F$-finite, then we have
\[
H^i\bigl(Y,\Omega^j_{Y/\mathbf F_p}(\log D_Y)(\lceil A\rceil-D_Y)\bigr)=0
\qquad
\bigl(i+j>\operatorname{rank}\Omega^1_{X/\mathbf F_p}\bigr).
\]
\end{theorem}




Log HT-splitting serves as the technical tool connecting blow-ups with these vanishing theorems.
For an $F$-finite regular integral scheme $X$ with a simple normal crossing divisor $D$, log HT-splitting yields a decomposition
\begin{equation}\label{eq:decomposition}
F_*\Omega^\bullet_{X/\mathbf F_p}(\log D)
\simeq
\bigoplus_{j=0}^{N}\Omega^j_{X/\mathbf F_p}(\log D)[-j],
\qquad
N=\operatorname{rank}\Omega^1_{X/\mathbf F_p},
\end{equation}
in $\mcalD_{\mathrm{qcoh}}(X)$. While we only prove this decomposition for smooth schemes in \cite{ishizuka2026HodgeTate}, the argument extends to regular schemes in the $F$-finite case (\Cref{thm:log-ht-regular}).

A central step of \Cref{general-KV-global} is to prove that log HT-splitting ascends under blow-ups along closed points (\Cref{theo:Ascent-log-HT}).
Then the resulting pair \((Y, D_Y)\) is log HT-split.
Combining \eqref{eq:decomposition} and the argument of \cite{hara1998Characterization}*{Corollary~3.8}, we obtain the logarithmic Akizuki--Nakano vanishing (\Cref{lem:Hara-vanishing}).
Furthermore, the first assertion of \Cref{general-KV-global} is reduced to the $F$-finite case.
Applying \Cref{general-KV-global} to the exceptional components and using the argument of \cite{CT19}*{Proposition~3.6} proves \Cref{general-Lipman}.


\subsection*{Acknowledgments}
This work began when the authors were invited to the Kinosaki Algebraic Geometry Symposium 2026 and were inspired by Shihoko Ishii's talk on her paper \cite{ishii2026KawamataViehweg}. We thank the organizers for the invitation and Shihoko Ishii for her inspiring talk and advice.
The authors wish to express their gratitude to Joseph Lipman and Hiromu Tanaka for valuable comments.

The first-named author was supported by JSPS KAKENHI Grant number JP24KJ1085.
The second-named author was supported by JSPS KAKENHI Grant number JP24K16889.

\subsection*{AI disclosure}
We used an LLM to assist in refining our arguments based on the ascent property of log HT-splitting (\Cref{theo:Ascent-log-HT}) and in constructing the counterexample to Lipman's vanishing conjecture (\Cref{counter-example}).
The authors have verified all mathematical arguments and take full responsibility for the content of this paper.

\section{Hodge--Tate splitting for \texorpdfstring{\(F\)}{F}-finite regular schemes}
Throughout this paper, $\Omega^i_{X/\F_p}$ is denoted by $\Omega_X^i$ for $\F_p$-scheme $X$.
Furthermore, we denote $\Omega^i_{X/\F_p}(\log D)$ for regular $\F_p$ scheme $X$ and simple normal crossing divisor $D$ on $X$ and its dual \(T_X(-\log D) \defeq \Omega^1_X(\log D)^{\vee}\).

\begin{definition}[cf.~\cite{ishizuka2026HodgeTate}]\label{def:log-HT-split}
    For a qcqs regular \(\setF_p\)-scheme \(X\) and a simple normal crossing divisor \(D \subseteq X\), we define the morphism
    \begin{equation*}
        F_{(X, D)}^{\dR} \colon \mcalO_X \to F_*\Omega^{\bullet}_X(\log D)
    \end{equation*}
    of complexes of \(\mcalO_X\)-modules induced by the Frobenius homomorphism on degree zero.
    We say that \((X, D)\) is \emph{log HT-split} if \(F_{(X, D)}^{\dR}\) admits a retraction in \(\mcalD_{\qcoh}(X)\).
\end{definition}

The statement below extends the smooth case of \cite{ishizuka2026HodgeTate}*{Theorem~3.15} to the case of $F$-finite and regular.

\begin{theorem}\label{thm:log-ht-regular}
Let \(X\) be an \(F\)-finite regular qcqs \(\F_p\)-scheme, and let \(D\) be a simple normal crossings divisor on \(X\).
Then the following conditions are equivalent:
\begin{enumerate}
\item \((X,D)\) is log HT-split.
\item There is an isomorphism
\begin{equation}\label{eq:log-decomposition}
F_*\Omega_X^{\bullet}(\log D)
\simeq
\bigoplus_{i\geq0}\Omega_X^i(\log D)[-i]
\qquad\text{in }\mcalD_{\qcoh}(X).
\end{equation}
\end{enumerate}
\end{theorem}

\begin{proof}
Write \(D=D_1+\cdots+D_m\), and let \(c_D\colon X\to S:=[\setA^1_{\F_p}/\setG_m]^m\) be the representable morphism classifying the inclusions \(\mcalO_X(-D_a)\hookrightarrow\mcalO_X\).
When \(D=0\), we take \(S=\Spec\F_p\).
We follow the proof of \cite{ishizuka2026HodgeTate}*{Theorem~3.15}, where \(X\) is smooth over a perfect field.
The additional point here is to establish the gerbe description and the relative de Rham and Cartier comparison isomorphisms under the assumption that \(X\) is regular and \(F\)-finite.

By Popescu's theorem \citeSta{07GC}, \(X\) and every scheme-theoretic intersection of components of \(D\) are locally ind-smooth over \(\F_p\).
Their cotangent complexes are therefore concentrated in degree zero, with flat modules of differentials, which are finite locally free by \(F\)-finiteness.
The same local calculation as in the proof of \cite{barz2025Logarithmic}*{Theorem~5.4} now gives
\begin{equation}\label{eq:relative-cotangent}
L_{X/S}\simeq\Omega_X^1(\log D)[0],
\qquad
\Omega_{X/S}^{\bullet}\simeq\Omega_X^\bullet(\log D)
\end{equation}
in \(\mcalD_{\qcoh}(X)\), with \(\Omega_X^1(\log D)\) finite locally free.

The cotangent criterion \citeSta{0D0L} shows that the base change of \(c_D\) along the standard atlas \(\setA^m_{\F_p}\to S\) is formally smooth and hence so is \(c_D\) itself.
The target of the morphism is an excellent scheme, so it is regular by \citeSta{0H7U} and locally ind-smooth by Popescu's theorem \citeSta{07GC}.
Consequently, \(c_D\) is flat and quasi-syntomic, and both the comparison of derived and ordinary de Rham complexes and the relative Cartier isomorphism follow from the smooth case by filtered colimits.

Set \(X^{(1)}:=X\times_{S,F_S}S\), let \(\pi\colon X^{(1)}\to X\) be the projection, and let \(F_{X/S}\colon X\to X^{(1)}\) be the relative Frobenius, so that \(F_X=\pi\circ F_{X/S}\).
As in the root-stack calculation in the proof of \cite{ishizuka2026HodgeTate}*{Proposition~3.12}, \(\pi\) is flat, \(\pi_*\) is exact on quasi-coherent sheaves, and \(\pi_*\mcalO_{X^{(1)}}=\mcalO_X\).

Let \(\nu\colon(X/S)^{\dR}\to X^{(1)}\) be the natural morphism, and write \(T_{X^{(1)}/S}:=(\Omega_{X^{(1)}/S}^1)^\vee\).
By flat base change in \eqref{eq:relative-cotangent}, \(L_{X^{(1)}/S}\simeq\pi^*\Omega_X^1(\log D)[0]\).
Since \(c_D\) is representable and quasi-syntomic, \cite{terentiuk2026OgusVologodsky}*{Lemma~3.22 and Remark~3.29} shows that \(\nu\) is a gerbe banded by \(T_{X^{(1)}/S}^{\sharp}\) and gives an isomorphism
\begin{equation}\label{eq:relative-comparison-2}
R\nu_*\mcalO_{(X/S)^{\dR}}\simeq F_{X/S,*}\Omega_{X/S}^{\bullet}
\end{equation}
in \(\mcalD_{\qcoh}(X^{(1)})\) compatible with each morphism from \(\mcalO_{X^{(1)}}\).
The factorization \(F_X=\pi\circ F_{X/S}\) and the relative Cartier isomorphism give
\begin{equation}\label{eq:relative-comparison}
\begin{aligned}
R\pi_*F_{X/S,*}\Omega_{X/S}^{\bullet}&\simeq F_*\Omega_X^\bullet(\log D),\\
\mcalH^i(F_{X/S,*}\Omega_{X/S}^{\bullet})&\simeq\Omega_{X^{(1)}/S}^i
\simeq\pi^*\Omega_X^i(\log D)
\end{aligned}
\end{equation}
in \(\mcalD_{\qcoh}(X^{(1)})\).
Applying \(\pi_*\) to the second isomorphism gives the logarithmic Cartier isomorphism
\begin{equation}\label{eq:log-cartier}
C_i\colon\mcalH^i(F_*\Omega_X^\bullet(\log D))
\xrightarrow{\sim}\Omega_X^i(\log D).
\end{equation}

Since \(X\) is quasi-compact, \eqref{eq:relative-comparison} shows that \(F_{X/S,*}\Omega_{X/S}^{\bullet}\) has bounded finite locally free cohomology.
Thus \(F_{X/S,*}\Omega_{X/S}^{\bullet}\) and \(\bigoplus_{i\geq0}\pi^*\Omega_X^i(\log D)[-i]\) are perfect.
The hypotheses used in the proofs of \cite{ishizuka2026HodgeTate}*{Proposition~3.13 and Theorems~3.5 and~3.7} are therefore satisfied.
In particular, the argument of Proposition~3.13 gives an isomorphism
\begin{equation}\label{eq:pullback-comparison}
L\pi^*F_*\Omega_X^\bullet(\log D)\xrightarrow{\sim}F_{X/S,*}\Omega_{X/S}^{\bullet}
\end{equation}
in \(\mcalD_{\qcoh}(X^{(1)})\) compatible with the unit maps from \(\mcalO_{X^{(1)}}\).
The proof of \cite{ishizuka2026HodgeTate}*{Theorem~3.15} now applies and gives the desired equivalence.
\end{proof}


\section{Logarithmic differentials and logarithmic Hodge--Tate splitting under blow-ups}
\label{sec:log-HT-splitting-blow-up}

Before studying the vanishing, we prepare the following lemma and definition.

\begin{lemma} \label{lemma:blow-up-ideal}
    Let \(X\) be a Noetherian scheme and let \(I \subseteq \mcalO_X\) be an ideal defining a regular closed immersion of positive codimension.
    The blow-up \(f \colon Y \defeq \Bl_I(X) \to X\) of \(X\) along \(I\) satisfies \(Rf_*\mcalO_Y(-mE) \cong I^m\) in \(\mcalD_{\qcoh}(X)\) for any \(m \geq 0\), where \(E\) is the exceptional divisor of \(f\).
    In particular, \(R^if_*\mcalO_Y(-mE) = 0\) for any \(i > 0\).
\end{lemma}

\begin{proof}
The assertion is local on $X$, so we may assume that $X$ is affine. Put $Z\defeq V(I) \subseteq X$. Since $I$ defines a regular immersion, the canonical homomorphism
\begin{equation*}
    \Sym_{\mcalO_Z}(I/I^2) \to \bigoplus_{a\geq0}I^a/I^{a+1}
\end{equation*}
is an isomorphism. Hence
\begin{equation*}
    E\simeq\setP_Z(I/I^2),\qquad \mcalO_Y(-E)|_E\simeq\mcalO_E(1).
\end{equation*}
The cohomology of projective space therefore gives
\begin{equation*}
    R(f|_E)_*\mcalO_E(m)\simeq I^m/I^{m+1}\qquad(m\geq0),
\end{equation*}
where the right-hand side is regarded as an $\mcalO_X$-module.

Since \(Y=\Proj\bigl(\bigoplus_{n \geq 0} I^n\bigr)\), we have an isomorphism \(I^m \xrightarrow{\cong} Rf_*\mcalO_Y(-mE)\) for all sufficiently large \(m\) by \citeSta{0AG6} and \citeSta{0AG7}.

For every $m\geq0$, consider the exact sequences
\begin{equation*}
    \begin{aligned}
        0& \to \mcalO_Y(-(m+1)E) \to \mcalO_Y(-mE) \to \mcalO_E(m) \to 0,\\
        0& \to I^{m+1} \to I^m \to I^m/I^{m+1} \to 0.
    \end{aligned}
\end{equation*}
Applying $Rf_*$ to the first sequence and comparing with the second through the natural morphisms, the preceding computation on $E$ shows that the assertion for $m+1$ implies the assertion for $m$. Descending induction proves the result.
\end{proof}

\begin{definition} \label{def:normal-crossings}
    Let \(X\) be a regular scheme of pure dimension \(d\) and let \(D \subset X\) be a simple normal crossing divisor.
    A regular closed subscheme \(C \subseteq X\) is said to have \emph{normal crossings with \(D\)} if, for each point \(\xi \in C\), there exists a regular system of parameters \(x_1, \dots, x_m\) of \(\mcalO_{X, \xi}\) such that \(C\) is defined by \(x_1 = \cdots = x_c = 0\) and \(D\) is defined by \(x_{i_1} \cdots x_{i_s} = 0\) for some \(1 \leq i_1 < \cdots < i_s \leq m\).
\end{definition}

\begin{example}
    Let \(X\) be a regular scheme and let \(D \subseteq X\) be a simple normal crossing divisor.
    Any closed point \(x \in X\) has normal crossings with \(D\): Indeed, we may assume that \(X = \Spec(A)\) is affine and \(x = \mfrakm \subseteq A\) is a maximal ideal.
    Then there exists a regular system of parameters \(x_1, \dots, x_d\) of \(A_{\mfrakm}\) such that \(D\) is defined by \(x_{i_1} \cdots x_{i_s} = 0\) for some \(1 \leq i_1 < \cdots < i_s \leq d\).
    Since \(x\) is defined by \(x_1 = \cdots = x_d = 0\) in \(A_{\mfrakm}\), it follows that \(x\) has normal crossings with \(D\).
\end{example}

In this section, we work over the following setting.

\begin{notation}\label{notation:regular-F-finite}
    Let \(X\) be a qcqs regular $F$-finite integral \(\F_p\)-scheme and let \(D \subset X\) be a simple normal crossing divisor.
    Let \(C \subseteq X\) be a regular closed subscheme of codimension \(c \geq 2\) having normal crossings with \(D\).
    Let $e$ be the cohomological dimension of $C$, that is, \(H^q(C, \mcalF) = 0\) for any coherent sheaf \(\mcalF\) on \(C\) and any \(q > e\).

    Put
    \begin{equation*}
        f \colon Y \defeq \Bl_C(X) \to X \quad \text{and} \quad D_Y \defeq (\widetilde{D} + E)_{\red},
    \end{equation*}
    where \(\widetilde{D}\) is the strict transform of \(D\) and \(E\) is the exceptional divisor of \(f\).
\end{notation}

\begin{lemma} \label{lem:blow-up-log-diff-pullback}
    Keep the setting of \Cref{notation:regular-F-finite} and set \(N \defeq \rank(\Omega_X^1)\).
    For any point \(\xi \in C\), there exists an affine open neighborhood \(U \subseteq X\) of \(\xi\) with \(V \defeq f^{-1}(U)\) and elements \(x_1, \dots, x_N\) in \(\mcalO_X(U)\) such that \(C \cap U \cong V(x_1, \dots, x_c)\) and \(D \cap U \cong V(x_{i_1} \cdots x_{i_s})\) for some \(1 \leq i_1 < \cdots < i_s \leq N\) and that
    the canonical morphism
    \begin{equation*}
        \restr{f^*\Omega^1_X(\log D)}{V} \to \restr{\Omega^1_Y(\log D_Y)}{V}
    \end{equation*}
    is equivalent to the canonical inclusion
    \begin{equation*}
        \mcalO_V^{\oplus N} \hookrightarrow \mcalO_V^{\oplus (N-c+r)} \oplus \mcalO_V(E)^{\oplus c-r},
    \end{equation*}
    where \(r \defeq \abs{\{i_1, \dots, i_s\} \cap \{1, \dots, c\}}\).
\end{lemma}

\begin{proof}
Choose a regular system of parameters \(x_1, \dots, x_n\) of \(\mcalO_{X, \xi}\) and a subset \(J \subseteq \{1, \dots, n\}\) such that \(C\) is defined by \(x_1 = \cdots = x_c = 0\) and \(D\) is defined by \(\prod_{j \in J} x_j = 0\) at \(\xi\).

Since \(\setF_p \to \kappa(\xi)\) is formally smooth, we have an exact sequence
\begin{equation*}
    0 \to \mfrakm_{\xi}/\mfrakm_{\xi}^2 \to \Omega^1_{\mcalO_{\xi}} \otimes \kappa(\xi) \to \Omega^1_{\kappa(\xi)} \to 0
\end{equation*}
of \(\mcalO_{X, \xi}\)-modules.
Taking elements \(x_{n+1}, \dots, x_N\) in \(\mcalO_{X, \xi}\) such that the differentials of their images in \(\kappa(\xi)\) form a basis of \(\Omega^1_{\kappa(\xi)}\), we can see that \(dx_1, \dots, dx_n, dx_{n+1}, \dots, dx_N\) form a basis of \(\Omega^1_{\mcalO_{X, \xi}}\) over \(\mcalO_{X,\xi}\) by Nakayama's lemma.

Represent the elements \(x_1, \dots, x_N\) by elements of an affine open neighborhood \(U\) of \(\xi\).
Considering the morphism \(\mcalO_U^{\oplus N} \to \Omega^1_U\) sending the standard basis vectors to \(dx_1, \dots, dx_N\) and the ideals \((x_1, \dots, x_c)\) and \((\prod_{j \in J} x_j)\), we can shrink \(U\) so that
\begin{equation*}
    \Omega^1_U \cong \bigoplus_{j=1}^N \mcalO_U dx_j, \quad C \cap U \cong V(x_1, \dots, x_c), \quad D \cap U \cong V(x_1 \cdots x_r \cdot \prod_{j \in J} x_j)
\end{equation*}
for some \(0 \leq r \leq c\) and \(J \subseteq \{c+1, \dots, N\}\).
Each permutation of $x_1,\ldots,x_c$ is a regular sequence in $R$, so we may shrink $U$ once more to ensure that $x_1,\ldots,x_c$ is a regular sequence in every order on $U$.

Set \(I \defeq (x_1, \dots, x_c)\) and \(V \defeq f^{-1}(U)\), which is the blow-up of \(U = \Spec(A)\) along \(I\).
Foe each \(1 \leq h \leq c\), the open subset \(V_h \defeq D_+(x_hT) \subseteq V\) covers \(V \cong \Proj(\bigoplus_{m \geq 0} I^m T^m)\) and is isomorphic to the affine spectrum of
\begin{equation*}
    B_h \defeq A[u_1, \dots, \widehat{u_h}, \dots, u_c]/(u_ix_h - x_i \mid 1 \leq i \leq c, i \neq h),
\end{equation*}
where the exceptional divisor \(E \cap V_h\) is defined by \(x_h = 0\).

For the components \(H_i \defeq V(x_i)\) of \(D\) with \(1 \leq i \leq r\) or \(i \in J\), the strict transform \(\widetilde{H}_i \subseteq V\) is the blow-up of \(H_i \cap U\) along \(C \cap H_i \cap U\) by \citeSta{080E} and the intersection \(\widetilde{H}_i \cap V_h\) can be computed as follows:
\begin{equation*}
    \widetilde{H}_i \cap V_h = \begin{cases}
        V_{B_h}(x_i) = \Spec(B_h/(x_i)) & (i \in J),\\
        V_{B_h}(u_i) = \Spec(B_h/(u_i)) & (1 \leq i \leq r, \  i \neq h),\\
        \emptyset & (i = h).
    \end{cases}
\end{equation*}
Therefore, the simple normal crossing divisor \(D_Y \cap V_h\) satisfies
\begin{equation*}
    D_Y \cap V_h \cong V_{B_h}(x_h \cdot \prod_{i=1, i \neq h}^r u_i \cdot \prod_{j \in J} x_j).
\end{equation*}

Using the identification \(dx_j = u_j dx_h + x_h du_j\) for \(1 \leq j \leq c, \  j \neq h\) on \(V_h\) and the above description of \(D_Y \cap V_h\),
we can see that
\begin{equation} \label{eq:blow-up-log-diff-basis}
    \restr{\Omega^1_V(\log D_Y)}{V_h} \cong B_h \dlog x_h \oplus \bigoplus_{i=1, i \neq h}^r B_h \dlog u_i \oplus \bigoplus_{i = r+1, i \neq h}^c du_i \oplus \bigoplus_{i = c+1}^N B_h \eta_i,
\end{equation}
where \(\eta_i\) is \(dx_i\) for \(i \notin J\) and \(d\log x_i\) for \(i \in J\) in which \(\dlog x_j = \dlog x_h + \dlog u_j\) holds for \(1 \leq j \leq c, \  j \neq h\).

Since \(D = V(x_1 \cdots x_r \cdot \prod_{j \in J} x_j)\) in \(U\), we have
\begin{equation} \label{eq:blow-up-log-diff-pullback}
    \restr{f^*(\Omega^1_U(\log D))}{V_h} \cong \bigoplus_{i = 1}^r B_h \dlog x_i \oplus \bigoplus_{i = r+1}^c B_h dx_i \oplus \bigoplus_{i = c+1}^N B_h \eta_i.
\end{equation}
So the canonical morphism \(\restr{f^*\Omega^1_U(\log D)}{V_h} \to \restr{\Omega^1_V(\log D_Y)}{V_h}\) is given by
\begin{align*}
    \dlog x_i &\mapsto \dlog x_i = \dlog x_h + \dlog u_i \quad (1 \leq i \leq r),\\
    dx_j &\mapsto dx_j = x_h(u_j\dlog x_h + du_j) \quad (r < j \leq c),\\
    \eta_i &\mapsto \eta_i \quad (c < i \leq N).
\end{align*}

On the other hand, on \(V_h\), the isomorphism \(\restr{\mcalO_V(E)}{V_h} \cong x_h^{-1}B_h\) holds and so we have an isomorphism
\begin{equation*}
    \Phi_h \colon \mcalO_{V_h}^{\oplus r} \oplus \mcalO_{V_h}(E)^{\oplus (c-r)} \oplus \mcalO_{V_h}^{\oplus (N-c)} \xrightarrow{\cong} \restr{\Omega^1_V(\log D_Y)}{V_h}
\end{equation*}
sending the standard basis vectors to \(\dlog x_1, \dots, \dlog x_r\), \(x_h^{-1}dx_{r+1}, \dots, x_h^{-1}dx_c\), and \(\eta_{c+1}, \dots, \eta_N\), where \(x_h^{-1}dx_j = u_j\dlog x_h + du_j\).
Therefore, the canonical morphism \(\restr{f^*\Omega^1_U(\log D)}{V_h} \to \restr{\Omega^1_V(\log D_Y)}{V_h}\) is identified with the canonical inclusion
\begin{equation*}
    \mcalO_{V_h}^{\oplus N} \hookrightarrow \mcalO_{V_h}^{\oplus (N-c+r)} \oplus \mcalO_{V_h}(E)^{\oplus (c-r)}
\end{equation*}
which is compatible with the gluing on overlaps \(V_h \cap V_{h'}\) for \(1 \leq h, h' \leq c\).
Thus we obtain the desired identification.
\end{proof}

\begin{lemma} \label{lemma:blow-up-log-diff-support}
    Keep the notation in \Cref{notation:regular-F-finite}.
    For every integer \(a \geq 0\), the vanishing \(R^{> 0}f_*\bigwedge^a T_Y(-\log D_Y) = 0\) holds and the canonical morphism
    \begin{equation} \label{eq:blow-up-log-diff-support}
        f_*\bigwedge^a T_Y(-\log D_Y) \to \bigwedge^a T_X(-\log D)
    \end{equation}
    is injective and its cokernel \(Q_a\) is killed by the power \(I^a\) of the ideal \(I \subseteq \mcalO_X\) defining \(C\).
    In particular, the induced morphism
    \begin{equation*}
        H^q(Y, \bigwedge^a T_Y(-\log D_Y)) \to H^q(X, \bigwedge^a T_X(-\log D))
    \end{equation*}
    is an isomorphism for any \(q > e+1\) and injective for \(q = e+1\).
\end{lemma}

\begin{proof}
    On each affine open neighborhood \(U\) of \(X\) as in \Cref{lem:blow-up-log-diff-pullback}, the wedge product \(\bigwedge^a T_Y(-\log D_Y)\) is a direct sum of line bundles of the form \(\mcalO_Y(-mE)\) for some \(0 \leq m \leq a\).
    This vanishes after applying \(R^{> 0}f_*\) by \Cref{lemma:blow-up-ideal}, which proves the vanishing assertion.

    Next, using again \Cref{lem:blow-up-log-diff-pullback}, the morphism \eqref{eq:blow-up-log-diff-support} is a direct sum of the canonical inclusion \(I^m \hookrightarrow \mcalO_X\) for some \(0 \leq m \leq a\), where \(I \subseteq \mcalO_X\) is the ideal defining \(C\).
    Therefore, the cokernel \(Q_a\) is killed by the power \(I^a\) of \(I\).

    Finally, the finite \(I\)-adic filtration of \(Q_a\) gives a coherent \(\mcalO_C\)-module on each graded piece, which vanishes after taking cohomology in degree \(q > e\) since \(e\) is the cohomological dimension of \(C\).
    Therefore, \(H^q(X, Q_a)\) vanishes for any \(q > e\), which proves the last assertion.
\end{proof}

We are now ready to prove the main result of this section.

\begin{theorem} \label{theo:Ascent-log-HT}
    Keep the notation in \Cref{notation:regular-F-finite} and assume that \((X, D)\) is log HT-split.
    Then every retraction of the canonical morphism \(\mcalO_{Y} \to \tau_{\leq e-1}F_*\Omega^{\bullet}_{Y}(\log D_Y)\) in \(\mcalD_{\qcoh}(Y)\) extends to a retraction of \(F_{(X, D)}^{\dR} \colon \mcalO_{Y} \to F_*\Omega^{\bullet}_{Y}(\log D_Y)\) in \(\mcalD_{\qcoh}(Y)\).
    In particular, if $C$ is affine, then $(Y,D_Y)$ is log HT-split.
\end{theorem}

\begin{proof}
    Consider the natural morphism
    \begin{equation} \label{eq:Ascent-log-HT-pullback}
        \alpha \colon Lf^*(F_*\Omega^{\bullet}_X(\log D)) \to F_*\Omega^{\bullet}_{Y}(\log D_Y)
    \end{equation}
    in \(\mcalD_{\qcoh}(Y)\).
    Since \(F_*\Omega^{\bullet}_X(\log D)\) has locally free cohomology sheaves \(\Omega^i_{X}(\log D)\) for any \(i \geq 0\), the derived pullback commutes with the truncation.
    Therefore, \(\alpha\) induces a morphism
    \begin{equation*}
        \alpha_{\leq a} \colon Lf^*\parenlr{\tau_{\leq a}F_*\Omega^{\bullet}_X(\log D)} \to \tau_{\leq a}F_*\Omega^{\bullet}_{Y}(\log D_Y)
    \end{equation*}
    compatible with the natural morphisms between truncations.
    Internal adjunction of \(Lf^*\) and \(Rf_*\) in \(\mcalD_{\qcoh}(X)\) gives a morphism
    \begin{equation} \label{eq:Ascent-log-HT-Dual}
        Rf_*\parenlr{(\tau_{\leq a}F_*\Omega^{\bullet}_Y(\log D_Y))^{\vee}} \to (\tau_{\leq a}F_*\Omega^{\bullet}_X(\log D))^{\vee}
    \end{equation}
    by using the isomorphism \(\mcalO_X \xrightarrow{\cong} Rf_*\mcalO_Y\) from \Cref{lemma:blow-up-ideal}.

    Consequently, we have a commutative diagram
    \begin{equation*}
        \begin{tikzcd}[column sep=small]
        {Rf_*\parenlr{\tau_{\leq a}F_*\Omega^{\bullet}_Y(\log D_Y)^{\vee}}} \arrow[d] & {Rf_*\parenlr{\parenlr{\tau_{\leq a+1}F_*\Omega^{\bullet}_Y(\log D_Y)}^{\vee}}} \arrow[l] \arrow[d] & {Rf_*\parenlr{\bigwedge^{a+1}T_{Y}(-\log D_Y)}[a+1]} \arrow[l] \arrow[d] \\
        {\parenlr{\tau_{\leq a}F_*\Omega^{\bullet}_X(\log D)}^{\vee}}                           & {\parenlr{\tau_{\leq a+1}F_*\Omega^{\bullet}_X(\log D)}^{\vee}} \arrow[l]                           & {\bigwedge^{a+1}T_{X}(-\log D)[a+1]} \arrow[l]                          
        \end{tikzcd}
    \end{equation*}
    for any \(a \geq 0\) in \(\mcalD_{\qcoh}(X)\), where the horizontal sequences are fiber sequences and the vertical morphisms are induced from \eqref{eq:Ascent-log-HT-Dual} and \Cref{lemma:blow-up-log-diff-support}.
    Taking \(R\Gamma(X, -)\) and the long exact sequence of cohomology, we have a commutative diagram
    \begin{equation} \label{eq:Ascent-log-HT-Hom}
        \begin{tikzcd}[column sep=small]
        {H^{a+2}(Y, \wedge^{a+1}T_{Y}(-\log D_Y))} \arrow[d] & {\Hom_{Y}(\tau_{\leq a}F_*\Omega_Y^{\bullet}(\log D_Y), \mcalO_{Y})} \arrow[d] \arrow[l] & {\Hom_{Y}(\tau_{\leq a+1}F_*\Omega_Y^{\bullet}(\log D_Y), \mcalO_{Y})} \arrow[d] \arrow[l] \\
        {H^{a+2}(X, \wedge^{a+1}T_{X}(-\log D))}                      & {\Hom_X(\tau_{\leq a}F_*\Omega_X^{\bullet}(\log D), \mcalO_{X})} \arrow[l]             & {\Hom_{X}(\tau_{\leq a+1}F_*\Omega_X^{\bullet}(\log D), \mcalO_{X})} \arrow[l]            
        \end{tikzcd}
    \end{equation}
    for any \(a \geq e-1\), where the left vertical arrow is injective by \Cref{lemma:blow-up-log-diff-support}.
    Moreover, the right lower horizontal arrow is surjective since the morphism \(\tau_{\leq a}F_*\Omega_X^{\bullet}(\log D) \to \tau_{\leq a+1}F_*\Omega_X^{\bullet}(\log D)\) is a split monomorphism in \(\mcalD_{\qcoh}(X)\) by the log HT-splitting of $(X,D)$ and \Cref{thm:log-ht-regular}.
    By the diagram chasing, we obtain the surjectivity of the right upper horizontal arrow for every $a \geq e-1$.
    In particular, we obtain the surjectivity of
    \[
{\Hom_{Y}(F_*\Omega_Y^{\bullet}(\log D_Y), \mcalO_{Y})} \to {\Hom_{Y}(\tau_{\leq e-1}F_*\Omega_Y^{\bullet}(\log D_Y), \mcalO_{Y})}.
    \]

Pick a retraction \(r \colon \tau_{\leq e-1}F_*\Omega^{\bullet}_{Y}(\log D_Y) \to \mcalO_{Y}\) in \(\mcalD_{\qcoh}(Y)\).
Then, by the surjectivity, we can extend \(r\) to a retraction
\begin{equation*}
        r' \colon F_*\Omega^{\bullet}_Y(\log D_Y) \to \mcalO_{Y}
    \end{equation*}
    of \(F_{(Y, D_Y)}^{\dR}\) in \(\mcalD_{\qcoh}(Y)\).
Thus, the pair $(Y,D_Y)$ is log HT-split, as desired.
\end{proof}




\section{Vanishing theorems}

First we prove the following vanishing theorem for \(F\)-finite log HT-split pairs.

\begin{lemma} \label{lem:Hara-vanishing}
    Let \(X\) be an \(F\)-finite regular qcqs integral \(\setF_p\)-scheme and let \(D \subseteq X\) be a simple normal crossing divisor.
    If \((X, D)\) is log HT-split, then for every ample \(\setQ\)-divisor \(A\) on \(X\) such that \(\Supp \{A\} \subseteq D\), we have
    \begin{equation*}
        H^i\left(X, \Omega^j_X(\log D)(\ceil{A} - D)\right) = 0 \qquad (i+j> \rank(\Omega^1_X)).
    \end{equation*}
\end{lemma}

\begin{proof}
    By \Cref{thm:log-ht-regular}, we have the decomposition
    \begin{equation*}
        F_*\Omega_{X}^{\bullet}(\log D) \simeq \bigoplus_{i=0}^{\rank(\Omega_X^1)} \Omega^i_X(\log D)[-i]
    \end{equation*}
    in \(\mcalD_{\qcoh}(X)\).
    By the proof of \cite{hara1998Characterization}*{Corollary~3.8}, we have the desired vanishing.
\end{proof}

\begin{notation}\label{notation:general-b-up}
    Let \(X\) be a regular integral \(\F_p\)-scheme of dimension \(d\) which is projective over an affine scheme.
    Let \(D = D_0 \subset X\) be a simple normal crossing divisor.
    Consider the finite sequence of morphisms
    \begin{equation*}
        Y \defeq Y_n \xrightarrow{f_n} Y_{n-1} \xrightarrow{f_{n-1}} \cdots \xrightarrow{f_2} Y_1 \xrightarrow{f_1} X
    \end{equation*}
    of blow-ups \(f_i \colon Y_i \to Y_{i-1}\) along centers \(C_{i-1} \subseteq Y_{i-1}\) of codimension at least two.
    Writing \(E_i \subseteq Y_i\) for the exceptional divisor of \(f_i\) and \(\widetilde{D}_{i-1} \subseteq Y_i\) for the strict transform of \(D_{i-1} \subseteq Y_{i-1}\), we put 
    \begin{equation*}
        D_i \defeq (\widetilde{D}_{i-1} + E_i)_{\red} \subseteq Y_i
    \end{equation*}
    inductively for \(i = 1, \dots, n\).
    Assume that \(C_i\) is affine and has normal crossings with \(D_i\) for any \(i = 0, \dots, n-1\) (see \Cref{def:normal-crossings}).
    Let \(f \colon Y \to X\) be the composition of \(f_i\) and let \(D_Y \defeq D_n \subseteq Y\) and \(E \subseteq Y\) be the reduced exceptional divisor of \(f\).
\end{notation}

\begin{theorem} \label{theo:Akizuki-Nakano-vanishing-global}
Keep the notation in \Cref{notation:general-b-up} and assume that \((X, D)\) is log HT-split and \(X\) is \(F\)-finite.
Let \(A\) be an ample \(\setQ\)-divisor on \(Y\) such that \(\Supp \{A\} \subseteq D_Y\).
Then the following vanishing holds:
\begin{equation*}
H^i\left(Y,\parenlr{\Omega^j_Y(\log D_Y)(\ceil{A} - D_Y)}\right) = 0 \qquad (i+j> \rank(\Omega^1_Y)).
\end{equation*}
\end{theorem}

\begin{proof}
By \Cref{theo:Ascent-log-HT}, the pair $(Y,D_Y)$ is log HT-split.
The assertion follows from \Cref{lem:Hara-vanishing}.
\end{proof}

\begin{lemma}\label{lem:kv-point-blowups-imperfect}
Keep the notation in \Cref{notation:general-b-up}.
Assume that $X$ is projective over a field $k$ of characteristic $p>0$ and \((X, D)\) is log HT-split, and that each center $C_i$ is a closed point.
Let $g:Y\to\Spec k$ be the structure morphism, and put $\omega_{Y/k}\defeq\mcalH^{-d}(g^!k)$.
Then, for every ample $\Q$-divisor $A$ on $Y$ such that $\Supp\{A\}\subseteq D_Y$, we have
\[
H^q(Y,\omega_{Y/k}(\ceil{A}))=0
\qquad(q>0).
\]
\end{lemma}

\begin{proof}
The pair $(X,D)$, the sequence of blow-ups and the boundary components descend to a finitely generated subfield $k_0\subseteq k$ over $\setF_p$. 
We denote the descended objects by adding $(-)_0$. After enlarging $k_0$, we may assume that $X_0$ is projective and regular with simple normal crossings boundary $D_0$, and that each center $C_{i,0}$ is a closed point.
We may also arrange that $A_0$ is ample, that $\Supp\{A_0\}\subseteq D_{Y,0}$, and that $\ceil{A_0}$ pulls back to $\ceil{A}$.

Let $\pi:X\to X_0$ be the projection. A $k_0$-linear retraction $k\to k_0$ induces an $\mcalO_{X_0}$-linear retraction $\pi_*\mcalO_X\to\mcalO_{X_0}$. 
Composing this with a retraction of \(F_{(X, D)}^{\dR}\) gives a morphism
\[
F_*\Omega^{\bullet}_{X_0} \to \pi_*F_*\Omega^{\bullet}_X \to \pi_*\mcalO_X \to \mcalO_{X_0}, 
\]
which is a retraction of \(F_{(X_0, D_0)}^{\dR}\) in \(\mcalD_{\qcoh}(X_0)\). 
Thus, \((X_0,D_0)\) is log HT-split.
Cohomology and the relative dualizing sheaf commute with field extension (\citeSta{0E2Y}). Thus it suffices to prove the assertion over $k_0$, and we replace $k$ by $k_0$.

Put
\[
N\defeq d+\dim_k\Omega^1_{k}=\rank(\Omega^1_Y).
\]
Since every center \(C_i\) is affine, \Cref{theo:Akizuki-Nakano-vanishing-global} in differential degree $N$ gives
\begin{equation}\label{eq:van:KV}
H^q\!\left(Y,\Omega^N_{Y}(\ceil{A})\right)=0
\qquad(q>0),    
\end{equation}
where we use
\[
\Omega_Y^N(\log D_Y)(-D_Y)
\simeq \Omega^N_{Y}.
\]

Since $Y$ is regular of dimension $d$, $g^!k\simeq\omega_{Y/k}[d]$.
Writing the canonical dualizing complex given in \cite{bhatt2026$F$finite}*{Theorem~1.0.1} as \(\omega_{(-)}^{\bullet}\), we have
\begin{equation*}
    \Omega_{Y}^N[N] \simeq \omega_Y^{\bullet} \simeq  g^!\omega_k^{\bullet} \simeq g^!(k[N-d]) \simeq  \omega_{Y/k}[N].
\end{equation*}
By \eqref{eq:van:KV}, we have
\[
H^q\!\left(Y,\omega_{Y/k}(\ceil{A})\right)=0
\qquad(q>0),
\]
as desired.
\end{proof}

\begin{theorem}\label{Lipman's-vanishing}
Let $R$ be a regular local ring and $f \colon Y \to X \defeq \Spec R$ be a composition of blow-ups along closed points.
Let $A$ be an $f$-nef $\Q$-divisor on $Y$ such that $\Supp\{A\} \subseteq \Exc(f)$.
Then we have
\begin{equation}\label{eq:Lipman}
R^if_*\omega_{Y/X}(\rup{A})=0 \qquad (i >0),    
\end{equation}
where $\omega_{Y/X} \defeq \mathcal{H}^0(f^{!}\cO_X)$.
\end{theorem}

\begin{proof}
Put $d \defeq \dim R$.
The assertion is immediate if $d\leq1$, so we assume that $d\geq2$.

Let 
\[
f \colon Y=Y_n \xrightarrow{f_n} Y_{n-1} \xrightarrow{f_{n-1}} \cdots \xrightarrow{f_1} Y_0=X
\]
be the sequence of blow-ups such that the blow-up center of $f_i$ is a closed point $P_i \in Y_{i-1}$.
Let $E_i$ be the strict transform of $\Exc(f_i)$ in $Y$.
Then $\Exc(f_i)$ is isomorphic to $\setP^{d-1}_{k_i}$ for the residue field $k_i$ of $P_i$, and
\[
D_i:=(\Exc(f_1 \circ \cdots \circ f_{i})-\Exc(f_i))|_{\Exc(f_i)}
\]
is a simple normal crossings divisor on $\setP^{d-1}_{k_i}$.
Then $E_i$ is obtained by a blow-ups along closed points starting form $\setP^{d-1}_{k_i}$ and
\[
\Delta_i := \restrlr{(\Exc(f)-E_i)}{E_i}
\]
is a sum of the exceptional divisors of $E_i \to \setP^{d-1}_{k_i}$ and the strict transform of $D_i$.

Then we have
\begin{equation}\label{eq:Lipman-component-vanishing}
H^q(E_i,\omega_{E_i/k_i}(\rup{L}))=0
\qquad(q>0)
\end{equation}
for every ample $\Q$-divisor $L$ on $E_i$ with $\Supp\{L\}\subseteq\Delta_i$.
Indeed, if $\operatorname{char}k_i=0$, the same assertion follows from Kawamata--Viehweg vanishing.
Otherwise, since $\setP^{d-1}_{k_i}$ is $F$-split, the pair $(\setP^{d-1}_{k_i},D_i)$ is log HT-split by \cite{ishizuka2026HodgeTate}*{Proposition 4.11}.
Thus, \eqref{eq:Lipman-component-vanishing} follows from \cref{lem:kv-point-blowups-imperfect}.

Then the desired vanishing \eqref{eq:Lipman} follows by \eqref{eq:Lipman-component-vanishing} and the same argument as in the proof of \cite{CT19}*{Proposition~3.6}.
We give the details in our setting for the reader's convenience.

Choose an effective integral exceptional divisor $G$ such that $-G$ is $f$-ample.
Such a divisor exists for a composition of blow-ups.
For a sufficiently small rational number $\varepsilon>0$, the divisor $A-\varepsilon G$ is $f$-ample and satisfies
\[
\rup{A-\varepsilon G}=\rup{A}.
\]
Replacing $A$ by $A-\varepsilon G$, we may assume that $A$ is $f$-ample.
Let $K_Y$ be a canonical divisor on $Y$, that is, $\cO_Y(K_Y)=\omega_{Y/X}$.
We take an integer $l>0$ such that
\[
H^q(Y,\cO_Y(K_Y+\rup{A-lG}))=0 \qquad (q>0).
\]
Set $t_0=0$ and
\[
t_i:=\inf\{t \geq t_{i-1} \mid \rup{A-tG} \neq \rup{A-t_{i-1}G}\}.
\]
Then there exists $m$ such that  $\rup{A-t_mG}=\rup{A-lG}$.
Take an irreducible decomposition
\[
\rup{A-t_{i-1}G}-\rup{A-t_{i}G}=F^{(i)}_1+\cdots+F^{(i)}_{r_i}.
\]
Then each $F^{(i)}_j$ is an $f$-exceptional divisor.
Set
\[
M^{(i)}_j:=K_Y+\rup{A-t_{i}G}+F^{(i)}_1+\cdots+F^{(i)}_{j}.
\]
Since $A-t_iG$ has integral coefficient with respect to $F^{(i)}_1,\ldots,F^{(i)}_{r_i}$, we have
\[
M^{(i)}_j=K_Y+F^{(i)}_j+\rup{(A-t_jG)+\varepsilon \sum_{l=1}^{j-1} F^{(i)}_l}
\]
for some $0<\varepsilon <1$ such that $A-t_jG+\varepsilon \sum_{l=1}^{j-1} F^{(i)}_l$ is ample. 
Since 
\[
\{A-t_jG+\varepsilon \sum_{l=1}^{j-1} F^{(i)}_l\} \leq  \Ext(f)-\sum_{l=j}^{r_i}F^{(i)}_j,
\]
the vanishing
\begin{equation}\label{eq:global-van-exceptional}
 H^q(F^{(i)}_j,\cO_{F^{(i)}_j}(M^{(i)}_j|_{F^{(i)}_j}))=0 \qquad (q>0) 
\end{equation}
follows from \eqref{eq:Lipman-component-vanishing}.

Next, we prove
\begin{equation}\label{eq:M^i_j}
 H^q(Y,\cO_{Y}(M^{(i)}_j))=0 \qquad (q>0)
\end{equation}
for every $i,j$.
By the choice of $l$ and $t_m$, the vanishing \eqref{eq:M^i_j} holds for $M^{(m-1)}_{r_{m-1}}$.
If \eqref{eq:M^i_j} holds for $M^{(i)}_j$, then \eqref{eq:M^i_j} holds for $M^{(i)}_j-F^{(i)}_j$ by the exact sequence
\[
0 \to \cO_Y(M^{(i)}_j-F^{(i)}_j) \to \cO_Y(M^{(i)}_j) \to \cO_{F^{(i)}_j}(M^{(i)}_j|_{F^{(i)}_j}) \to 0
\]
and \eqref{eq:global-van-exceptional}.
Since
\[
M^{(i)}_j-F^{(i)}_j=
\begin{cases}
    M^{(i)}_{j-1} &  (j >1) \\
    M^{(i-1)}_{r_{i-1}} & (j=1)
\end{cases}
\]
the vanishing \eqref{eq:M^i_j} follows by the inductive argument.

Consequently, we obtain
\[
H^q(Y,\cO_Y(K_Y+\rup{A}))=0 \qquad (q>0).
\]
\end{proof}

\begin{remark}
Since $f$ in \Cref{Lipman's-vanishing} is a local complete intersection morphism of virtual relative dimension zero, it locally factors as $Y\xrightarrow{i}P\xrightarrow{p}X$, where $p$ is smooth of relative dimension $n$ and $i$ is a regular immersion of codimension $n$.
Writing $\mcalI$ for the ideal sheaf of $i$, the duality formulas for smooth morphisms and regular immersions give
\[
f^!\mcalO_X
\simeq
\det\bigl(i^*\Omega^1_{P/X}\bigr)
\otimes
\det(\mcalI/\mcalI^2)^{-1},
\]
concentrated in degree zero; see the proof of \citeSta{0E9Z}.
In particular, $\omega_{Y/X}:=\mcalH^0(f^!\mcalO_X)$ is an invertible sheaf naturally identified with $f^!\mcalO_X$.

The conormal sequence gives a presentation
\[
\mcalI/\mcalI^2
\xrightarrow{\varphi}
i^*\Omega^1_{P/X}
\longrightarrow
\Omega^1_{Y/X}
\longrightarrow0,
\qquad
\varphi([g])=dg.
\]
After choosing local bases of the two locally free sheaves of rank $n$, let $M$ be the matrix representing $\varphi$.
Then $\mcalJ_f$ is locally generated by $\det M$.
Since $f$ is birational, this determinant is nonzero, and hence $\mcalJ_f$ is invertible.
Under the preceding duality isomorphism, the determinant of the conormal map defines the canonical section of $\omega_{Y/X}$ corresponding to $1$ on the locus where $f$ is an isomorphism.
Writing $K_f$ for its zero divisor, we obtain
\[
\mcalJ_f=\mcalO_Y(-K_f),
\qquad
\omega_{Y/X}\simeq\mcalO_Y(K_f)=\mcalJ_f^{-1}.
\]
Thus $\omega_{Y/X}$ agrees with Lipman's sheaf $\mcalO_Y:\mcalJ_f$, viewed inside the common function field of $X$ and $Y$; see \cite{lipman1994Adjoints}*{(1.3)} and \cite{lipman2008Vanishing}*{Remarks~2.3}.

Let $\omega_X^{\bullet}$ be any normalized dualizing complex on $X$, and put $d:=\dim X$.
Since $X$ is regular, we have $\omega_X^{\bullet}\simeq\mcalL[d]$ for an invertible sheaf $\mcalL$ on $X$.
The induced dualizing complex $\omega_Y^{\bullet}:=f^!\omega_X^{\bullet}$ therefore has dualizing sheaf
\[
\omega_Y:=\mcalH^{-d}(\omega_Y^{\bullet})
\simeq\omega_{Y/X}\otimes f^*\mcalL.
\]
For any invertible sheaf $\mcalM$ on $Y$, the projection formula gives
\[
R^if_*(\omega_Y\otimes\mcalM)
\simeq R^if_*(\omega_{Y/X}\otimes\mcalM)\otimes\mcalL.
\]
Consequently, the vanishing in the theorem also holds for the dualizing sheaf induced by any dualizing complex on $X$.
\end{remark}

\section{Counterexamples}

\begin{example}\label{counter-example}
In $\F_p[x,y,z]$, put
\begin{align*}
 \m&:=(x,y,z),\\
 J&:=(x^py-xy^p,\ x^pz-xz^p,\ y^pz-yz^p),\\
 P&:=x\prod_{a\in\setF_p}(y-ax)\prod_{a,b\in\setF_p}(z-ax-by),\\
 \mfraka&:=J+\m^{p+2},\\
 \mfrakb&:=(P)+\m^2\mfraka^p.
\end{align*}
The polynomial $P$ is the product of defining equations of all the $\setF_p$-lines in $\setP^2$.
For
\[
R:=\F_p[x,y,z,t],\qquad  r=p^2+2p+2,\qquad I=(\mfrakb,t^r),
\]
there is a composition of blow-ups along regular centers $\pi:Y\to\A^4$ such that $I\mcalO_Y$ is invertible and
\[
 H^1(Y,\omega_{Y}\otimes I\mcalO_Y)\ne0.
\]
Here $\omega_{Y}=\det \Omega_{Y}$.
In particular, this gives a counterexample to \cite{lipman1994Adjoints}*{Conjecture~(2.2)} for every prime $p$.
\end{example}

\begin{proof}

\smallskip\noindent\textbf{1. Construction of $B$.}
Let
\[
 \beta \colon B\xrightarrow{h}B_1\xrightarrow{g}B_0\xrightarrow{\beta_0}\setA^3
\]
be the following sequence of blow-ups.
First, $\beta_0$ is the blow-up of the origin, with exceptional divisor $E_0\simeq\setP^2$.
Next, $g$ is the blow-up along the union $Z\subset E_0$ of all the $\setF_p$-points.
Finally, $h$ is the blow-up along the strict transforms of all the $\setF_p$-lines in $E_0$.
These last centers are smooth and pairwise disjoint, since any two distinct $\setF_p$-lines meet at an $\setF_p$-point.

Let $T_1$ be the sum of the exceptional divisors of $g$, and let $S_1$ be the strict transform of $E_0$ on $B_1$.
Put $E_1=g^*E_0=S_1+T_1$, $E=h^*E_1$, and $T=h^*T_1$, and let $F$ be the sum of the exceptional divisors of $h$.
If $S$ is the strict transform of $E_0$ on $B$, then $E=S+T+F$.
This reduced divisor is simple normal crossings.

We compute the pullback of $\mfrakb$.
On the chart $x=a,y=au,z=av$ of $B_0$, we have
\[
 \mfraka\mcalO_{B_0}=a^{p+1}(u^p-u,v^p-v,a).
\]
The analogous formulas on the other charts show that $\mfraka\mcalO_{B_0}=\mcalO_{B_0}(-(p+1)E_0)\cI_{Z}$, where $\mathcal{I}_Z$ is the defining ideal of $Z$ in $B_0$, and hence $\mfraka\mcalO_{B_1}=\mcalO_{B_1}(-(p+1)E_1-T_1)$.
Set $N=p^2+p+1$, and let $H_1$ denote the strict transform on $B_1$ of $P=0$.
Since each $\setF_p$-point lies on exactly $p+1$ of the $\setF_p$-lines, we obtain
\begin{align*}
 \m^2\mfraka^p\mcalO_{B_1}
 &=\mcalO_{B_1}(-(N+1)E_1-pT_1),\\
 \divisor_{B_1}(P)
 &=H_1+NE_1+(p+1)T_1.
\end{align*}
Using $E_1-T_1=S_1$, it follows that
\[
 \mfrakb\mcalO_{B_1}
 =\mcalO_{B_1}(-NE_1-(p+1)T_1)
   \bigl(\mcalO_{B_1}(-H_1)+\mcalO_{B_1}(-S_1)\bigr).
\]
The ideal $\mcalO_{B_1}(-H_1)+\mcalO_{B_1}(-S_1)$ defines centers of $h$.
Consequently,
\begin{equation}\label{eq:pullback}
 \mfrakb\mcalO_B=\mcalO_B(-D),\qquad
 D=NE+(p+1)T+F=NS+rT+(N+1)F.
\end{equation}

\smallskip\noindent\textbf{2. The nonvanishing on $B$.}
Set $\lambda=(2p+3)/r$ and $q=2p-2$.
The canonical divisor formula for the successive blow-ups gives $K_B=2E+2T+F$.
We have
\[
 \lambda N=2p+1-\frac{p-1}{r},\qquad
 \lambda r=2p+3,\qquad
 \lambda(N+1)=2p+1+\frac{p+4}{r}.
\]
It follows that
\begin{equation}\label{eq:key}
 K_B-\lfloor\lambda D\rfloor=-qE-T.
\end{equation}
Put $\mcalL=\omega_B(-\lfloor\lambda D\rfloor)$.
Since $-qE-T=h^*(-qE_1-T_1)$, \Cref{lemma:blow-up-ideal} yields
\[
 R(g\circ h)_*\mcalL
 \simeq\mcalO_{B_0}(-qE_0)\otimes\cI_{Z}.
\]
The space $B_0$ is the total space of $\mcalO_{\setP^2}(-1)$.
Its affine projection $\eta:B_0\to\setP^2_{\F_p}$ gives
\[
 \eta_*\bigl(\mcalO_{B_0}(-qE_0)\otimes\cI_{Z}\bigr)
 \simeq\cI_{Z/\setP^2}(q)\oplus\bigoplus_{n\ge1}\mcalO_{\setP^2}(q+n),
\]
where $\cI_{Z/\setP^2}$ is the defining ideal of $Z$ in $\P^2$.
Therefore,
\begin{equation}\label{eq:nonzero}
 H^1(B,\mcalL)
 \simeq H^1(\setP^2_{\F_p},\cI_{Z/\setP^2}(q))\ne0.
\end{equation}

We prove the last nonvanishing by showing that the evaluation map
\[
 \operatorname{ev}:H^0(\setP^2_{\F_p},\mcalO(q))
 \longrightarrow H^0(Z,\mcalO_Z(q))\simeq \F_p^Z
\]
is not surjective.
Indeed, the restriction sequence and the vanishing $H^1(\setP^2,\mcalO(q))=0$ give an exact sequence
\[
 H^0(\setP^2,\mcalO(q))
 \xrightarrow{\operatorname{ev}} \F_p^Z
 \longrightarrow H^1(\setP^2,\cI_{Z/\setP^2}(q))
 \longrightarrow 0.
\]

Take $\varphi\in H^0(\setP^2,\mcalO(q))$.
For each $Q=[a:b:c]\in\setP^2(\setF_p)$, set $\varphi(Q)=\varphi(a,b,c)$.
This value is independent of the choice of homogeneous coordinates in $\setF_p$, since $\varphi(sa,sb,sc)=s^q\varphi(a,b,c)=\varphi(a,b,c)$ for every $s\in\setF_p^\times$.
Under the above identification, the evaluation map sends $\varphi$ to $(\varphi(Q))_{Q\in Z}$.

We describe the evaluation map explicitly.
For each $Q\in Z=\P^2(\F_p)$, choose a nonzero representative $v_Q\in\setF_p^3$ and define $\varphi(Q)=\varphi(v_Q)$.
We have
\[
 (p-1)\sum_{Q\in Z}\varphi(Q)
 =\sum_{v\in\setF_p^3}\varphi(v)=0.
\]
The last equality follows because every monomial of degree $2(p-1)$ has an exponent $e<p-1$, and $\sum_{a\in\setF_p}a^e=0$ for every such $e$, including $e=0$.
It follows that
\[
 \operatorname{Im}(\operatorname{ev})
 \subseteq
 \left\{(c_Q)_{Q\in Z}\in \F_p^Z
 \,\middle|\,
 \sum_{Q\in Z}c_Q=0\right\}.
\]
However, the vector $(1)_{Q\in Z}$ does not belong to this hyperplane, since $|Z|=p^2+p+1$.
Thus $\operatorname{ev}$ is not surjective, and the exact sequence above gives $H^1(\setP^2_{\F_p},\cI_{Z/\setP^2}(q))\ne0$, proving \eqref{eq:nonzero}.

\smallskip\noindent\textbf{3. Principalization and the split injection.}
Let $V=B\times\setA^1_t$, let $a:V\to B$ be the projection, and use the same notation for divisors on $B$ and their pullbacks to $V$.
The morphism $V\to \A^4$ is obtained by taking the product with $\setA^1_t$ of each blow-up in the construction of $B$.
In particular, it is a composition of blow-ups along smooth centers.
For $I_0=(\mfrakb,t^r)\subset \F_p[x,y,z,t]$, equation~\eqref{eq:pullback} gives
\[
 \cI:=I_0\mcalO_V=(\mcalO_V(-D),t^r).
\]
Put $H_t=(t=0)$ and $\Delta=S+T+F+H_t$.
The ideal $\cI$ is monomial with respect to the simple normal crossings divisor $\Delta$.

Starting with $(V,\Delta)$, we successively blow up codimension-two closed boundary strata contained in the locus where the pullback of $\cI$ is not invertible.
At each step, we replace the boundary by the sum of its strict transform and the exceptional divisor.
Let $\rho:Y\to V$ denote the composite.
By \cite{Gow05}*{Theorem~2}, the centers can be chosen so that this process terminates after finitely many steps with $\cI\mcalO_{Y}$ invertible.

In coordinates adapted to the boundary, each center is defined by two coordinate parameters, so each blow-up is toric and preserves smoothness and the simple normal crossings property of the boundary.
Thus, in adapted \'etale charts, $\rho$ is obtained by base change from a toric log resolution of the corresponding monomial ideal, as in \cite{Bli04}*{Section~2.2}.
The action of $\mathbb G_m$ given by scaling $t$ preserves every boundary stratum, so it lifts through these blow-ups to $Y$.

Write $\cI\mcalO_{Y}=\mcalO_{Y}(-G)$ and set
\[
 \mcalF=\omega_{Y}(-G)
 =\omega_{Y}\otimes I_0\mcalO_{Y},\qquad f=a\circ\rho.
\]
The inclusion $\mcalF\subseteq\omega_{Y}$ and the equality $\rho_*\omega_{Y}=\omega_V$ identify $f_*\mcalF$ with a subsheaf of
\[
 a_*\omega_V=\bigoplus_{j\ge0}\omega_B\,t^jdt.
\]
We claim that, as $\mcalO_B$-modules,
\begin{equation}\label{eq:coefficient}
 f_*\mcalF
 =\bigoplus_{j\ge0}\omega_B(-\lfloor c_jD\rfloor)\,t^jdt,
 \qquad
 c_j=\max\left\{0,1-\frac{j+1}{r}\right\}.
\end{equation}

To prove this claim, choose adapted \'etale coordinates $u_1,u_2,u_3$ on $B$ and write $D=\sum_{i=1}^3d_i(u_i=0)$ with $d_i\ge0$.
Then $\cI=(u_1^{d_1}u_2^{d_2}u_3^{d_3},t^r)$.
Apply \cite{Bli04}*{Theorem~2} with exponent $1$ on the toric model, and then use \'etale base change.
This computes $\rho_*\omega_{Y}(-G)$ by the interior of the Newton polyhedron of $\cI$.
In terms of ordinary differential forms, a monomial differential
\[
 u^\alpha t^j\,du_1\wedge du_2\wedge du_3\wedge dt,
 \qquad \alpha_i,j\ge0,
\]
belongs to $f_*\mathcal{F}$ precisely when $(\alpha_1+1,\alpha_2+1,\alpha_3+1,j+1)$ lies in that interior.
The Newton polyhedron is the sum of the segment joining $(d_1,d_2,d_3,0)$ to $(0,0,0,r)$ and the nonnegative orthant.
Consequently, the required inequalities are
\[
 \frac{\alpha_i+1}{d_i}+\frac{j+1}{r}>1
 \qquad(d_i>0).
\]
For $0\le j\le r-2$, these are equivalent to $\alpha_i\ge\lfloor c_jd_i\rfloor$.
For $j\ge r-1$, they impose no further condition, and coordinates with $d_i=0$ impose only regularity.
Thus the coefficient of $t^jdt$ is exactly $\omega_B(-\lfloor c_jD\rfloor)$.

The lifted $\mathbb G_m$-action makes $f_*\mcalF$ a graded $\mcalO_B$-submodule of $a_*\omega_V$, with $t^jdt$ of weight $j+1$.
It is therefore the direct sum of its weight components.
Since $t$ is a global coordinate and coordinate changes on $B$ do not mix these weights, the coefficient identifications and the coefficient projections glue globally.
This proves \eqref{eq:coefficient}.
For $j_0=p^2-2$, we have $c_{j_0}=1-(p^2-1)/r=\lambda$, so \eqref{eq:coefficient} gives that  $\mcalL$ is an $\mcalO_B$-direct summand of $f_*\mcalF$.
The Leray spectral sequence yields
\[
 0\ne H^1(B,\mcalL)
 \hookrightarrow H^1(B,f_*\mcalF)
 \hookrightarrow H^1(Y,\mcalF),
\]
where the first injection is induced by $\iota$.
Thus, we obtain
\[
H^1(Y,\omega_{Y}\otimes I_0\mcalO_{Y}) \neq 0.
\]
\end{proof}

\end{document}